\documentclass[11pt]{article}
\usepackage{amsmath,amsfonts,amsthm,amssymb}
\usepackage{bm,mathrsfs}
\usepackage{xcolor}
\usepackage{graphicx}
\usepackage{float}
\usepackage{subcaption}
\usepackage{fancyhdr,multirow}
\usepackage{booktabs,longtable,hhline}
\usepackage{algorithm,algorithmic}
\usepackage{authblk}
\usepackage[top=2.5cm, bottom=2.5cm, left=3cm, right=3cm]{geometry}
\usepackage[colorlinks=true,linkcolor=red,citecolor=green!100!white,urlcolor=black]{hyperref}
\allowdisplaybreaks[4]

\newtheorem{theorem}{Theorem}
\newtheorem{assumption}{Assumption}

\newtheorem{lemma}{Lemma}

\newtheorem{remark}{Remark}

\numberwithin{equation}{section}

\title{Fine-Grained Generalization Bounds for\\ Deep Convolutional Neural Operators\thanks{The work described in this paper is supported by the National Natural Science Foundation of China under Grant No. 12571099 and by the Discovery Project (DP240101919) of the Australian Research Council.}}

\author[1]{Guanhang Lei}
\author[2]{Lei Shi\thanks{Corresponding author.}}
\author[3]{Ding-Xuan Zhou}

\affil[1]{Department of Mathematics, \linebreak
The University of Hong Kong, Hong Kong, China \linebreak
Email: ghlei@hku.hk}

\affil[2]{School of Mathematical Sciences, \linebreak
Shanghai Key Laboratory for Contemporary Applied Mathematics, \linebreak
Center for Applied Mathematics, \linebreak
Fudan University, Shanghai, China \linebreak
Email: leishi@fudan.edu.cn}

\affil[3]{School of Mathematics and Statistics, \linebreak
University of Sydney, Sydney NSW 2006, Australia \linebreak
Email: dingxuan.zhou@sydney.edu.au}

\begin{document}
	\maketitle
\begin{abstract}
	We study the data-driven learning of linear integral operators by deep convolutional neural operators. General nonlinear operator classes with only Lipschitz or finite-order Fr\'echet smoothness are known to suffer from the curse of parametric complexity, so fast algebraic learning rates require additional structures. We focus on Calder\'on-Zygmund and pseudo-differential type operators whose non-standard wavelet representations are numerically sparse. This multiscale sparsity is naturally matched by a deep convolutional neural operator called BCR-Net. We formulate an empirical risk minimization framework for linear BCR-Nets trained from input-output samples and prove a fast polynomial generalization bound of order $\mathcal{O}(n^{-a})$ up to logarithmic factors. Numerical experiments examine how the empirical rates vary with dimension, regularity, the order of vanishing moments, and translation invariance. 
\end{abstract}
	

\section{Introduction}\label{section: Introduction}

Operator learning aims to learn mappings between infinite-dimensional function spaces. As deep learning has achieved a remarkable success in finite-dimensional classification and regression, there has been a surge of interest in developing deep learning methods for operator learning. Representative deep-learning-based operator learning models include DeepONet \cite{Lu2021Learninga}, Fourier neural operators (FNO) \cite{Li2021Fourier}, PCA-Net \cite{Bhattacharya2021Model}, and Transolver \cite{Wu2024Transolver}. These models use neural network architectures adapted to infinite-dimensional inputs and outputs and are commonly referred to as neural operators. They can be trained by a physics-informed approach \cite{Raissi2019Physicsinformed}, or by a data-driven approach based on paired input-output observations.

A central theoretical question for data-driven operator learning is how many training samples are needed for reliable predictions, which calls for generalization analysis. The generalization theory for neural operators is much subtler than that for the classical finite-dimensional regression. Since both the input and the output are infinite-dimensional, a neural operator usually admits an encoder-network-decoder form. The encoder and decoder discretize the input and output function spaces, and the network learns the finite-dimensional mapping from data. Reducing the discretization error requires increasing the dimension $d$, while the number of parameters required to achieve a desired approximation error $\varepsilon$ usually increases exponentially with the dimensions: a typical rate is $\mathcal{O}\left(\varepsilon^{-d/r}\right)$, where $r$ is a regularity index. This is the so-called ``curse of parametric complexity" \cite{Lanthaler2023Operator}: the required size cannot grow algebraically with the inverse error. The curse of parametric complexity ultimately leads to the curse of sample complexity, that the generalization error cannot decay at a polynomial rate in the sample size $n$. An early manifestation of this obstruction was established in \cite{Mhaskar1997Neural} for the approximation of nonlinear functionals within the framework of nonlinear $n$-widths. Several recent works have also clarified these generic difficulties in operator learning from both upper bound and lower bound perspectives. See \cite{Lanthaler2023Operator,Kovachki2024Data,Adcock2026Sharp,Cheng2026Learning}. Generally, Lipschitz or finite-order Fr\'echet differentiability alone cannot guarantee polynomial rates.

Polynomial sample rates therefore require additional structure beyond Lipschitz or finite-order Fr\'echet smoothness. One successful direction is holomorphy \cite{Reinhardt2026Statistical, Adcock2024Optimal}. Another perspective is developed in \cite{Kovachki2024Data}. They demonstrate that if an operator class can be approximated by a neural operator architecture with algebraic growth in the number of parameters, then this parametric efficiency can imply algebraic data efficiency. Examples include using PCA-Nets \cite{Lanthaler2023Operator} or FNOs \cite{Kovachki2021Universal} to approximate operators arising from the Darcy flow and Navier-Stokes equations. \cite{Grohs2025Theory-to-Practice} derives upper bounds on the best-possible convergence rate of any learning algorithm under this parametric efficiency condition.

This paper follows this viewpoint, but focuses on a more specific and more structured class of operators: linear integral operators with wavelet-compressible kernels. Recent studies \cite{Jin2022Minimax,DeHoop2023Convergence,Boulle2022Learning,Boulle2023Learning,Stepaniants2023Learning,Subedi2025Controlling,Chen2026Convergence} show that algebraic rates can be recovered for linear operator learning once the operator contains enough exploitable structure. In this paper, we study linear integral operators. Many solution operators in partial differential equations admit Green's function representations and can therefore be treated as integral operators. For Calder\'on-Zygmund and pseudo-differential type kernels, the non-standard wavelet representation, introduced by Beylkin, Coifman, and Rokhlin in \cite{Beylkin1991Fast}, exhibits rapid off-diagonal decay. After applying suitable wavelet encoders and decoders, the infinite-dimensional operator is transformed into an approximately sparse multiscale matrix. This sparsity is precisely the inductive bias built into the so-called BCR-Net \cite{Fan2019BCR-Net}, a deep convolutional neural operator based on the non-standard wavelet form. In contrast with fully prescribed numerical compression estimators, we study the data-driven setting where the BCR-Net parameters are learned from input-output samples. We demonstrate that suitable regularity assumptions for operators, input functions and wavelets can be exploited to obtain fast polynomial sample rates for the empirical risk minimization (ERM) estimator.

The main contributions of this paper are as follows.
\begin{itemize}
	\item We formulate a data-driven framework for Calder\'on-Zygmund and pseudo-differential operators. The target operator is represented by a numerically sparse multiscale matrix in the non-standard wavelet form. We then connect it with a trainable deep convolutional neural operator model called BCR-Net.
	
	\item We show that a linear BCR-Net exactly represents the truncated and compressed non-standard wavelet form of the target operator. We derive separate bounds for the truncation and compression errors, explicitly characterizing their dependence on the input regularity, the operator order, and the number of wavelet vanishing moments.

	\item We derive a statistical error bound for the BCR-Net class by counting the sign patterns of the squared loss and applying relative deviation inequalities. The fast bound we prove depends on the number of free parameters and the operator norm of the network, without a sup-norm restriction on parameters. 
	
	\item We establish a fast convergence upper bound for the generalization error of the BCR-Net ERM estimator, which is the main result of this paper and stated in Theorem~\ref{theorem: main result}. Up to logarithmic factors, the rate is $\mathcal{O}(n^{-a})$, with
	\[
		a=
		\left\{
            \begin{aligned}
				&\frac{2\mu m}{d(\mu+m+\lambda_+)+2\mu(m+\lambda_+)}, && \text{if $T$ is not translation invariant}, \\
				&\frac{2\mu m}{d(m+\lambda_+)+2\mu(m+\lambda_+)}, && \text{if $T$ is translation invariant}.
			\end{aligned}
        \right.
	\]
	Here $d$ is the spatial dimension, $r$ is the input regularity, and $\lambda_+=\lambda\lor0$ is the positive part of the operator order. We take an $M>|\lambda|$ such that each wavelet has at least $M$ vanishing moments. In the Calder\'on-Zygmund case, we require the kernel estimates with order $M$. The truncation and compression exponents are $m=(r-\lambda)\land(M-\lambda_+)$ and $\mu=M+\lambda_+$.
	
	\item We complement the theory with a comprehensive set of numerical experiments for both translation invariant and non-translation invariant operators, examining how the empirical learning rates vary with dimension, regularity, the order of vanishing moments, and translation invariance. 
\end{itemize}

The rest of the paper is organized as follows. Section~\ref{section: Preliminaries and Main Results} introduces the non-standard wavelet form and BCR-Net framework, formulates the learning problem, and presents the main result in Theorem~\ref{theorem: main result}. Section~\ref{section: Approximation Analysis} proves the deterministic approximation bounds arising from discretization and compression. Section~\ref{section: Statistical Analysis} establishes the statistical bounds for the BCR-Net class and combines them with the approximation estimates to prove the main theorem. Section~\ref{section: Numerical Experiments} reports numerical experiments. Section~\ref{section: Conclusion} concludes the paper and discusses possible extensions to nonlinear operators.

\section{Preliminaries and Main Results}\label{section: Preliminaries and Main Results}

\subsection{The Wavelet System}\label{subsection: The wavelet system}

Let $\varphi$ and $\psi^{(i)}$, $1\leq i\leq 2^d-1$, be the scaling function and wavelets of a compactly supported orthonormal wavelet system on $\mathbb{R}^d$. Fix $M\geq1$. We assume that each wavelet has at least $M$ vanishing moments, that is,
\begin{equation}\label{eq:vanishing-moments}
	\int_{\mathbb{R}^d} x^\alpha\psi^{(i)}(x)\,\mathrm{d}x=0, \quad |\alpha|<M.
\end{equation}
On $\mathbb{T}^d$, we use the periodizations $\varphi_{j,k}$ and $\psi_{j,k}^{(i)}$ of $2^{jd/2}\varphi(2^j x-k)$ and $2^{jd/2}\psi^{(i)}(2^j x-k)$. At each scale $j\geq0$, the index $k$ ranges over $\Lambda_j=\{0,\ldots,2^j-1\}^d$. The scaling functions and wavelets at scale $j$ form orthonormal bases of $V_j$ and $W_j$, respectively, with
\[
	V_{j+1}=V_j\oplus W_j, \quad \dim V_j=2^{jd}, \quad L^2(\mathbb{T}^d)=V_0\oplus\bigoplus_{j\geq0}W_j.
\]
Let $h$ and $g^{(i)}$ be the scaling and wavelet filters, each of support length $S$ in every coordinate. With spatial indices taken modulo $2^{j}$ at level $j$, the refinement relations read
\[
	\varphi_{j,k} = \sum_{m\in\mathbb{Z}^d}h_m\varphi_{j+1,2k+m}, \quad \psi_{j,k}^{(i)} = \sum_{m\in\mathbb{Z}^d}g_m^{(i)}\varphi_{j+1,2k+m}.
\]
Taking inner products with $f\in L^2(\mathbb{T}^d)$ gives the scaling and wavelet coefficients
\[
	s_{j,k} = \langle f,\varphi_{j,k}\rangle = \sum_{m\in\mathbb{Z}^d} h_m s_{j+1,2k+m}, \quad d_{j,k}^{(i)} = \langle f,\psi_{j,k}^{(i)}\rangle = \sum_{m\in\mathbb{Z}^d} g_m^{(i)} s_{j+1,2k+m}.
\]
These stride-two convolutions define the orthogonal transform $O_j$:
\[
	\bigl(O_j s_{j+1,\cdot}\bigr)(k)
	= \bigl(d_{j,k}^{(1)},\ldots,d_{j,k}^{(2^d-1)},s_{j,k}\bigr)^{\mathrm T}, \quad k\in\Lambda_j.
\]
In the inverse transform $O_j^{\mathrm T}$, the coefficient at $2k+\varepsilon$, $\varepsilon\in\{0,1\}^d$, uses only filter offsets $m\equiv\varepsilon\pmod{2}$. Each parity class therefore requires a convolution of width at most $\lceil S/2\rceil$ in each coordinate.

\subsection{The Non-Standard Wavelet Form}\label{subsection: The Non-Standard Wavelet Form}

Consider the linear integral operator $T$ associated with a kernel $K$ on $\mathbb{T}^d \times \mathbb{T}^d$ given by
\[
	T(f)(x) = \int_{\mathbb{T}^d} K(x,y)f(y)\,\mathrm{d}y, \quad x\in \mathbb{T}^d, f \in L^2(\mathbb{T}^d).
\]
Let $P_j:L^2(\mathbb{T}^d) \to V_j$ be the orthogonal projection and let $Q_j=P_{j+1}-P_j$. At the finest scale $J$, the Galerkin truncation is $T_J = P_JTP_J$. Using the telescoping identity and the decomposition $V_{j+1}=V_j\oplus W_j$, we obtain the non-standard form
\[
	T_J = P_0TP_0 + \sum_{j=0}^{J-1}\left(Q_jTP_j + P_jTQ_j + Q_jTQ_j\right).
\]
Expanding each term in the wavelet basis yields matrices
\[
	\begin{aligned}
		\alpha_j^{(i_1, i_2)}(k_1, k_2) &= \langle \psi_{j,k_1}^{(i_1)}, T\psi_{j,k_2}^{(i_2)} \rangle, \quad \beta_j^{(i)}(k_1, k_2) = \langle \psi_{j,k_1}^{(i)}, T\varphi_{j,k_2} \rangle, \\
		\gamma_j^{(i)}(k_1, k_2) &= \langle \varphi_{j,k_1}, T\psi_{j,k_2}^{(i)} \rangle, \quad \delta_j(k_1, k_2) = \langle \varphi_{j,k_1}, T\varphi_{j,k_2} \rangle, \\
		& k_1, k_2 \in \Lambda_j, \quad i, i_1, i_2 = 1, \ldots, 2^d-1, \quad j = 0, \ldots, J-1.
	\end{aligned}
\]
Denote by $A_j$, $B_j$, and $C_j$ the block matrices built from $\alpha_j^{(i_1,i_2)}$, $\beta_j^{(i)}$, and $\gamma_j^{(i)}$, respectively, and let
\[
	D_j =
	\begin{bmatrix}
		(d_{j,k}^{(1)})_{k \in \Lambda_j}\\
		\vdots\\
		(d_{j,k}^{(2^d-1)})_{k \in \Lambda_j}
	\end{bmatrix},
	\quad
	S_j = (s_{j,k})_{k \in \Lambda_j}.
\]
Then the non-standard form can be written as the sparse block system
\begin{equation}\label{equation: nonstandard block matrix}
	\begin{bmatrix}
		A_{J-1} & B_{J-1} &        &        &                 \\
		C_{J-1} & O       &        &        &                 \\
				&         & \ddots &        &                 \\
				&         &        & A_0    & B_0             \\
				&         &        & C_0    & \delta_0(0,0)
	\end{bmatrix}
	\begin{bmatrix}
		D_{J-1}\\
		S_{J-1}\\
		\vdots\\
		D_0\\
		S_0
	\end{bmatrix}.
\end{equation}

For Calder\'on-Zygmund operators and pseudo-differential operators, \cite{Beylkin1991Fast} shows that the non-standard coefficients decay rapidly away from the diagonal. To be more precise, write $|x-y|$ for the periodic distance induced by the maximum norm. In the Calder\'on-Zygmund case, we take $\lambda=0$ and assume that, for $x\ne y$, the kernel satisfies the estimates of order $M$
\begin{equation}\label{eq:cz-estimate}
	\vert \partial_x^{\alpha} K(x,y) \vert + \vert \partial_y^{\alpha} K(x,y) \vert \leq \frac{C}{\vert x-y \vert^{d+\vert \alpha \vert}}, \quad 0 \leq \vert \alpha \vert \leq M.
\end{equation}
In the pseudo-differential case, let $\lambda\in\mathbb{R}$ be the order of $T$ and let $T^*$ be its formal $L^2$-adjoint. For $k\in\mathbb{Z}^d$, set $e_k(x)=e^{2\pi\mathrm{i} k\cdot x}$. The symbols of $T$ and $T^*$ are defined by
\[
    \sigma(x,k)=\overline{e_k(x)}(Te_k)(x),\quad \sigma^*(x,k)=\overline{e_k(x)}(T^*e_k)(x).
\]
Assume that both symbols admit smooth extensions to $\mathbb{T}^d\times\mathbb{R}^d$, denoted by the same symbols, such that for all multi-indices $\alpha$ and all $(x,\xi)\in\mathbb{T}^d\times\mathbb{R}^d$,
\begin{equation}\label{eq:symbol-estimate}
    |\partial_\xi^\alpha\sigma(x,\xi)|
    +|\partial_\xi^\alpha\sigma^*(x,\xi)|
    \leq C_{\alpha}
    (1+|\xi|)^{\lambda-|\alpha|}.
\end{equation}
This assumption is weaker than the standard Hörmander class of type $(1,0)$. For $k_1,k_2\in\Lambda_j$, define the periodic grid distance
\[
	\Delta_j(k_1,k_2)=\min_{v\in\mathbb{Z}^d}\|k_1-k_2+2^jv\|_\infty.
\]
Let $\lambda_+=\lambda\lor0$ and $\mu=M+\lambda_+$. Under suitable assumptions, Lemma~\ref{lemma: wavelet coefficient decay} below shows that each coefficient $c_j$ of type $\alpha_j^{(i_1,i_2)}$, $\beta_j^{(i)}$, or $\gamma_j^{(i)}$ satisfies
\begin{equation}\label{eq:wavelet-decay}
	|c_j(k_1,k_2)|\lesssim 2^{\lambda j}(1+\Delta_j(k_1,k_2))^{-d-M-\lambda}.
\end{equation}
Therefore each block matrix is numerically sparse. For a bandwidth $B\geq1$, we set these entries to zero whenever $\Delta_j(k_1,k_2)>B$, and denote the resulting compressed operator by $T_J^B$. Let $\kappa_J=\sqrt J$ if $\lambda=0$ and $\kappa_J=1$ otherwise. Lemma~\ref{lemma: compression error} below gives the operator norm bound
\begin{equation}\label{equation: compressed operator error}
	\|T_J-T_J^B\|_{L^2(\mathbb{T}^d)\to L^2(\mathbb{T}^d)}
	\lesssim \kappa_J\,2^{\lambda_+J}B^{-\mu}.
\end{equation}

\subsection{The BCR-Net Architecture}\label{subsection: The BCR-Net Architecture}

BCR-Net is a deep convolutional neural implementation of the non-standard wavelet algorithm proposed in \cite{Fan2019BCR-Net}. To introduce its architecture, we first define the $d$-dimensional convolution layer as
\[	
	\begin{aligned}
		& \mathrm{Conv}^d(N_{\mathrm{in}}, c_{\mathrm{in}}, c_{\mathrm{out}}, w, l, \sigma): \mathbb{R}^{N_{\mathrm{in}} \times c_{\mathrm{in}}} \to \mathbb{R}^{N_{\mathrm{out}} \times c_{\mathrm{out}}}, \quad N_{\mathrm{out}} =  N_{\mathrm{in}}/l, \\
		& \mathrm{Conv}^d(N_{\mathrm{in}}, c_{\mathrm{in}}, c_{\mathrm{out}}, w, l, \sigma)(X) = \bigg(\sigma\bigg( \sum_{j=\mathbf{1}_d}^{w} \sum_{c'=1}^{c_{\mathrm{in}}} W_{j,c,c'} X_{j+(i-\mathbf{1}_d)l, c'} + b_{i, c} \bigg)\bigg)_{i=\mathbf{1}_d, c=1}^{N_{\mathrm{out}}, c_{\mathrm{out}}}.
	\end{aligned}
\]
Here $N_{\mathrm{in}} = (N_{\mathrm{in}, 1}, \cdots, N_{\mathrm{in}, d})$ and $N_{\mathrm{out}}$ are the input and output shapes, $c_{\mathrm{in}}$ and $c_{\mathrm{out}}$ are the number of input and output channels, $w= (w_1, \cdots, w_d)$ is the kernel size, $\mathbf{1}_d \leq j \leq w$ means $j=(j_1,\ldots,j_d)$ satisfies $1 \leq j_\ell \leq w_\ell$ for $\ell = 1, \ldots, d$, $l$ is the stride and we assume that $l$ divides each component of $N_{\mathrm{in}}$, $\sigma$ is the activation function, and circular padding is applied. We also define the $d$-dimensional locally connected layer
\[
	\begin{aligned}
		& \mathrm{LC}^d(N_{\mathrm{in}}, c_{\mathrm{in}}, c_{\mathrm{out}}, w, l, \sigma): \mathbb{R}^{N_{\mathrm{in}} \times c_{\mathrm{in}}} \to \mathbb{R}^{N_{\mathrm{out}} \times c_{\mathrm{out}}}, \quad N_{\mathrm{out}} =  N_{\mathrm{in}}/l, \\
		& \mathrm{LC}^d(N_{\mathrm{in}}, c_{\mathrm{in}}, c_{\mathrm{out}}, w, l, \sigma)(X) = \bigg(\sigma\bigg( \sum_{j=\mathbf{1}_d}^{w} \sum_{c'=1}^{c_{\mathrm{in}}} W_{i,j,c,c'} X_{j+(i-\mathbf{1}_d)l, c'} + b_{i, c} \bigg)\bigg)_{i=\mathbf{1}_d, c=1}^{N_{\mathrm{out}}, c_{\mathrm{out}}}.
	\end{aligned}
\]
A locally connected layer has the same local receptive field but uses location-dependent kernels, so parameter sharing is removed. Hence the weight matrix $W$ of a convolution layer has shape $w \times c_{\mathrm{out}} \times c_{\mathrm{in}}$, while the weight matrix of a locally connected layer has shape $N_{\mathrm{out}} \times w \times c_{\mathrm{out}} \times c_{\mathrm{in}}$. $b \in \mathbb{R}^{N_{\mathrm{out}} \times c_{\mathrm{out}}}$ is the bias term for both layers.

Assume that the filters $h$ and $g^{(i)}$ have support length $S$ in each coordinate. The orthogonal transform $O_j$ and inverse $O_j^{\mathrm T}$ can be implemented by convolution layers
\[
	\begin{aligned}
		&\mathrm{Conv}^d((2^{j+1}, \cdots, 2^{j+1}), 1, 2^d, (S, \cdots, S), 2, \mathrm{id}), \\
		&\mathrm{Conv}^d((2^{j}, \cdots, 2^{j}), 2^d, 2^d,
		(\lceil S/2\rceil, \cdots, \lceil S/2\rceil), 1, \mathrm{id}),
	\end{aligned}
\]
respectively. Here, $\mathrm{id}$ denotes the identity activation function. The $2^d$ output channels of the convolution implementing $O_j$ represent the $2^d-1$ groups of wavelet coefficients together with one group of scaling coefficients, while the $2^d$ output channels of the convolution implementing $O_j^{\mathrm{T}}$ represent the parity-separated components of the finer-scale scaling coefficients. With suitable reshaping operations, these channels can always be reordered to match the coefficient vector in the block representation \eqref{equation: nonstandard block matrix}, or merged back into one original scaling coefficient vector. Consequently, using $J$ convolution layers, we can recursively compute the scaling coefficients $S_j$ and wavelet coefficients $D_j$ at all scales from the finest-scale scaling coefficients $S_J$ of $f$. Conversely, another $J$ convolution layers reconstruct the finest-scale scaling coefficients of $T_J(f)$ from its coefficients in the non-standard representation.

Between the forward and inverse transforms, BCR-Net applies a scale-wise sparse operator block. At level $j$, the tensor formed by stacking the coefficients $D_j$ and $S_j$ has shape $(2^j,\ldots,2^j,2^d)$. We center the circular padding so that the offsets range over $\{-B,\ldots,B\}^d$, which realizes the band $\Delta_j\leq B$. If several offsets coincide modulo $2^j$ in each coordinate, we assign the corresponding coefficient to one representative and set the other weights to zero. The compressed block thus acts through the locally connected layer
\[
	\mathrm{LC}^d((2^j,\ldots,2^j), 2^d, 2^d, (2B+1,\ldots,2B+1), 1, \mathrm{id}).
\]
At $j=0$, a locally connected layer $\mathrm{LC}^d(1, 1, 1, 1, 1, \mathrm{id})$ represents the scalar $\delta_0(0,0)$.

\begin{figure}[htb]
	\centering
	\includegraphics[width=\textwidth]{\detokenize{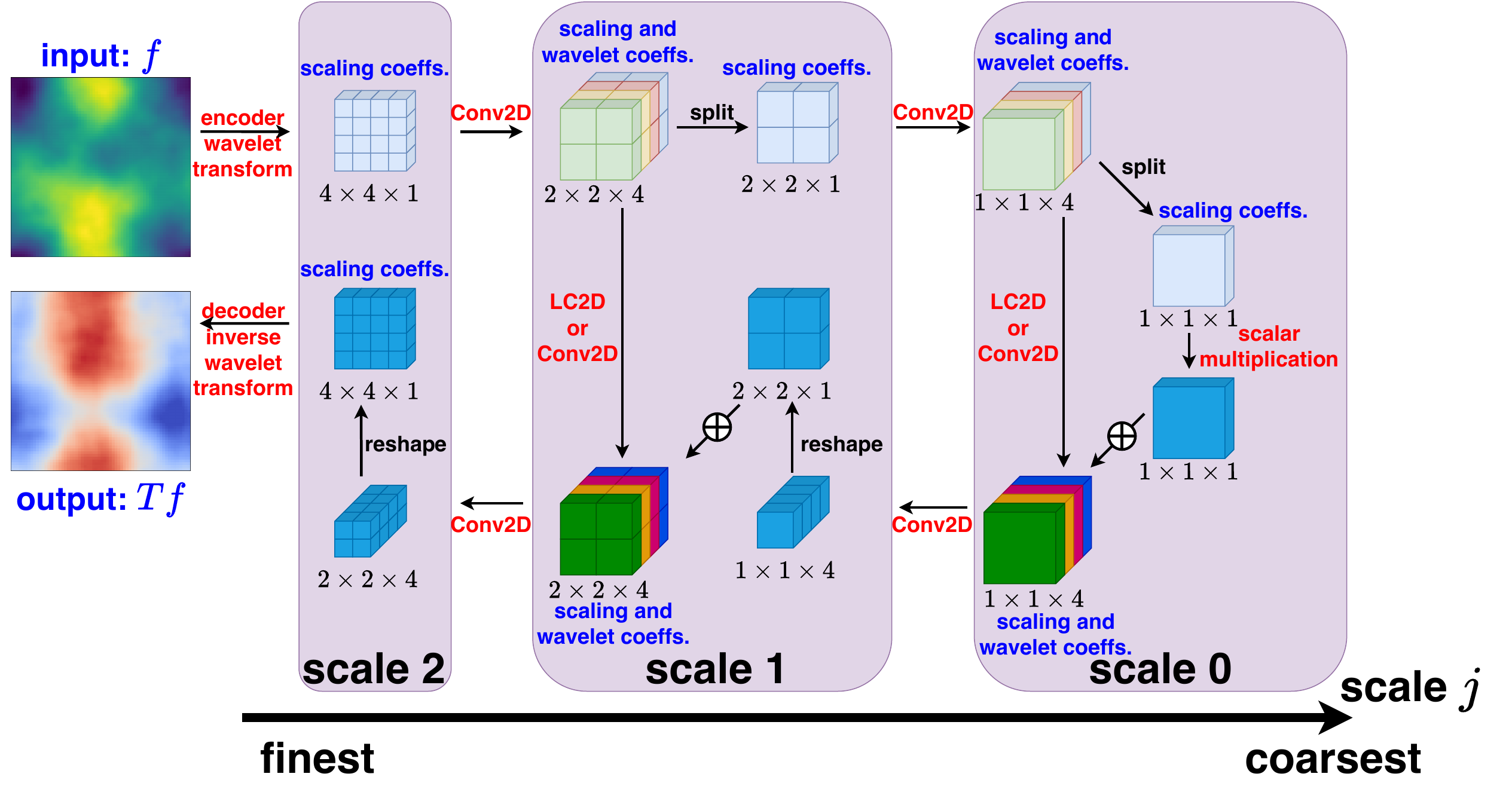}}
	\caption[BCR-Net architecture]{Architecture of BCR-Net. The figure illustrates the two-dimensional case for approximating the operator $T_2=P_2TP_2$. Each block represents a scaling coefficient or a wavelet coefficient, and its size indicates the corresponding resolution scale. The three tensor dimensions give the numbers of entries along the $x$-direction, the $y$-direction, and the channel direction, respectively. The colors distinguish different coefficient types: blue denotes scaling coefficients, while red, yellow, and green denote the three types of wavelet coefficients in two dimensions.}
	\label{fig:BCRNet-architecture}
\end{figure}

This construction exactly represents the compressed operator $\mathbf{T}_J^B$, the matrix realization of $T_J^B$, by a linear BCR-Net. The forward transform, scale-wise sparse operator blocks, and inverse transform are summarized in Figure~\ref{fig:BCRNet-architecture}.

Since the bias terms are fixed to zero, it is clear that the number of free parameters in the convolutional part is $\mathcal{O}(JS^d)$ and the number in the locally connected part is $\mathcal{O}(2^{Jd}B^d)$. The total number of free parameters satisfies
\begin{equation}\label{equation: BCRNet parameter count}
	\mathcal{S} = \mathcal{O}(JS^d + 2^{Jd}B^d).
\end{equation}
If $T$ is translation invariant, then $K(x,y)=\widetilde K(x-y)$ and, for every $k\in\Lambda_j$,
\[
	\alpha_j^{(i_1,i_2)}(k_1+k,k_2+k)
	=\alpha_j^{(i_1,i_2)}(k_1,k_2),
\]
with the indices understood periodically. The same identity holds for the $\beta_j^{(i)}$ and $\gamma_j^{(i)}$ blocks. Each banded block is therefore circulant along its spatial indices and can be represented by a convolutional layer rather than a locally connected layer. Parameter sharing reduces the number of free parameters to
\begin{equation}\label{equation: BCRNet parameter count if translation invariant}
	\mathcal{S} = \mathcal{O}(JS^d + JB^d).
\end{equation}

\subsection{Main Results}\label{subsection: Main Results}

We now formulate the operator learning problem. Let $\rho$ be a probability distribution on the Sobolev space $H^r(\mathbb{T}^d)$ with
\[
	\operatorname{supp}\rho \subset \{f \in H^r(\mathbb{T}^d): \|f\|_{H^r(\mathbb{T}^d)} \leq R\}, \quad r\geq0.
\]
For resolution level $J > 0$, define the encoder and decoder by
\[
	\mathcal{E}_J(f) = (\langle f,\varphi_{J,k}\rangle)_{k \in \Lambda_J} \in \mathbb{R}^{N_J}, \quad \mathcal{D}_J(c) = \sum_{k \in \Lambda_J} c_k \varphi_{J,k},
\]
where $N_J=2^{Jd}$. Given i.i.d. samples $\{f_i\}_{i=1}^n \sim \rho$, the training data for BCR-Net is $D_n = \{(\mathcal{E}_J(f_i),\mathcal{E}_J(Tf_i))\}_{i=1}^n$.

For fixed $(J,B,S,Q)$, let $\mathcal{F}(J,B,S,Q)$ be the class of all linear BCR-Nets with finest scale $J$, bandwidth $B$, filter support length $S$, and matrix realizations whose $\ell^2$ operator norm $\|F\|_{2\to2}$ is bounded by $Q$. We always take $Q$ sufficiently large so that $\mathbf{T}_J^B \in \mathcal{F}(J,B,S,Q)$, where $\mathbf{T}_J^B$ is the matrix realization of the compressed operator $T_J^B$. For brevity, write $\mathcal{F}=\mathcal{F}(J,B,S,Q)$. For $F:\mathbb{R}^{N_J} \to \mathbb{R}^{N_J}$, define the Bochner population risk, discretized population risk, and empirical risk by
\[
	\begin{aligned}
		\mathcal{R}(F) &= \int_{H^r(\mathbb{T}^d)} \|\mathcal{D}_J(F(\mathcal{E}_J(f))) - T f\|_{L^2(\mathbb{T}^d)}^2 \, \mathrm{d}\rho(f), \\
		\mathcal{R}_J(F) &= \int_{H^r(\mathbb{T}^d)} \|F(\mathcal{E}_J(f)) - \mathcal{E}_J(Tf)\|_2^2 \, \mathrm{d}\rho(f), \\
		\mathcal{R}_{J,n}(F) &= \frac{1}{n} \sum_{i=1}^n \|F(\mathcal{E}_J(f_i)) - \mathcal{E}_J(Tf_i)\|_2^2.
	\end{aligned}
\]
The empirical risk minimizer is defined by
\begin{equation}\label{equation: ERM for BCRNet}
	F_{J,n} = \arg\min_{F \in \mathcal{F}} \mathcal{R}_{J,n}(F).
\end{equation}

Let $\mathbf{T}_J$ and $\mathbf{T}_J^B$ be the matrix realizations of $T_J$ and $T_J^B$, respectively. Then the error decomposition takes the form
\begin{equation}\label{equation: BCRNet error decomposition}
	\mathcal{R}_J(F_{J,n}) = \mathcal{R}_J(\mathbf{T}_J) + \left(\mathcal{R}_J(\mathbf{T}_J^B)-\mathcal{R}_J(\mathbf{T}_J)\right) + \left(\mathcal{R}_J(F_{J,n})-\mathcal{R}_J(\mathbf{T}_J^B)\right).
\end{equation}
The first two terms are deterministic and correspond to the approximation error of BCR-Net, while the last term is stochastic and corresponds to the statistical error.

We now collect the assumptions used in our theoretical analysis.

\begin{assumption}\label{assumption: input regularity}
	Let $r \geq 0$ and $R > 0$. The input functions are sampled from a distribution $\rho$ supported on the $H^r$-ball of radius $R$.
\end{assumption}

\begin{assumption}\label{assumption: operator regularity}
	One of the following regularity conditions holds:
	\begin{enumerate}
		\item[(i)] The kernel $K$ satisfies the Calder\'on-Zygmund estimates \eqref{eq:cz-estimate} with order $M$. In this case, we set $\lambda=0$ and assume $r>0$.
		\item[(ii)] The operator $T$ is pseudo-differential of order $\lambda\in\mathbb{R}$ with $r>\lambda$. The symbols of $T$ and $T^*$ admit smooth extensions satisfying \eqref{eq:symbol-estimate} for all multi-indices $\alpha$.
	\end{enumerate}
	In both cases we assume the Sobolev mapping properties
	\[
		T:H^r(\mathbb{T}^d)\to H^{r-\lambda}(\mathbb{T}^d),
		\quad
		T:H^\lambda(\mathbb{T}^d)\to L^2(\mathbb{T}^d),
	\]
	and denote the maximum of these two finite operator norms by $\|T\|$.
\end{assumption}

\begin{assumption}\label{assumption: wavelet regularity}
	Each wavelet has at least $M>|\lambda|$ vanishing moments as in \eqref{eq:vanishing-moments}. The scaling function $\varphi$ and the wavelets $\psi^{(i)}$ belong to $H^s(\mathbb{R}^d)$ for some $s\geq\lambda_+$.
	The filters $h$ and $g^{(i)}$ are finitely supported with support length $S$ in each coordinate.
\end{assumption}

Under these assumptions, we set
\[
	\lambda_+=\lambda\lor0, \quad m=(r-\lambda)\land(M-\lambda_+), \quad \mu=M+\lambda_+.
\]

\begin{remark}\label{remark: wavelet tradeoff}
	Assumption~\ref{assumption: wavelet regularity} requires the wavelets to possess Sobolev regularity, vanishing moments, and compact support simultaneously, although these three properties generally compete with one another. For example, the one-dimensional Daubechies wavelet $\mathrm{db}M$ has $M$ vanishing moments and the shortest support among orthonormal wavelets with this property, corresponding to a filter length $S=2M$, but its smoothness is comparatively limited. \cite{Eirola1992Sobolev} showed that the Sobolev regularity exponent of $\mathrm{db}M$ grows asymptotically as $0.2075M$. For $M=1,2,3,4$, the corresponding exponents are approximately $0.5,1,1.415,1.775$, respectively. \cite{Daubechies1988Orthonormal} established analogous linear asymptotic bounds for the H\"older regularity exponent of $\mathrm{db}M$, with an upper coefficient of approximately $0.2075$ and a lower coefficient of approximately $0.1936$. Conversely, Coiflets provide higher regularity at the cost of a longer support for a comparable number of vanishing moments \cite{Daubechies1993Orthonormal}. Meyer wavelets represent a different tradeoff since they are smooth and have infinite support \cite{Meyer1993Wavelets}.
\end{remark}

Our main theorem gives a fast learning rate for data-driven BCR-Net.

\begin{theorem}\label{theorem: main result}
	Suppose that Assumptions~\ref{assumption: input regularity}, \ref{assumption: operator regularity}, and~\ref{assumption: wavelet regularity} hold. Fix the wavelet system and hence the filter length $S$. Without translation invariance, set
	\[
		a=\frac{2\mu m}{d(\mu+m+\lambda_+)+2\mu(m+\lambda_+)},
		\quad b=1.
	\]
	If $T$ is translation invariant and the network uses the corresponding shared weights, define
	\[
		a=\frac{2\mu m}{d(m+\lambda_+)+2\mu(m+\lambda_+)},
		\quad b=2.
	\]
	In both cases set $c=1-a(m+\lambda_+)/m$. For every $n\geq3$, choose $J\geq1$ and $B\geq1$ and a norm bound $Q$ such that
	\[
		2^J\asymp n^{a/(2m)},\quad
		B\asymp n^{\frac{a(m+\lambda_+)}{2\mu m}},\quad
		Q=C_Q\,2^{\lambda_+J},
	\]
	where $C_Q$ is sufficiently large. If $F_{J,n}$ is the empirical risk minimizer in \eqref{equation: ERM for BCRNet}, then with probability at least $1-\exp(-n^c\log^b n)$, there holds
	\begin{equation}\label{equation: main generalization bound}
		\|\mathcal{D}_J\circ F_{J,n}\circ\mathcal{E}_J-T\|_{L^2_\rho}^2
		=\mathcal{R}(F_{J,n})
		\lesssim n^{-a}\log^b n.
	\end{equation}
\end{theorem}

To see how the regularity parameters affect the rate, first consider the case without translation invariance. Then
\[
	a=\left(1+\frac{\lambda_+}{m}+\frac{d}{2m}
	+\frac{d}{2\mu}+\frac{d\lambda_+}{2\mu m}\right)^{-1}.
\]
For fixed $d$, $M$, and $\lambda$, increasing $r$ improves the rate until $r$ reaches $M+(\lambda\land0)$, where $m$ saturates at $M-\lambda_+$. Increasing $M$ always improves the compression exponent $\mu$ even after $m$ reaches $r-\lambda$.

The operator order distinguishes differential and smoothing behavior. For $\lambda>0$, increasing $\lambda$ slows the rate. For $\lambda\leq0$, the compression exponent is $\mu=M$ and the truncation exponent is $m=(r-\lambda)\land M$. Stronger smoothing then improves the rate until $r-\lambda$ reaches $M$. 

For translation-invariant operators, parameter sharing removes the spatial factor $2^{Jd}$ from the parameter count for the operator blocks and hence the term $d/(2m)$ from $a^{-1}$. In particular, for $\lambda\leq0$ we have $a=(1+d/(2M))^{-1}$, independent of both $r$ and $\lambda$. In all cases the exponent decreases with $d$ and approaches the Monte Carlo rate $1$ as $r$ and $M$ tend to infinity with $d$ and $\lambda$ fixed.

\section{Approximation Analysis}\label{section: Approximation Analysis}

We need the following Schur's test lemma.

\begin{lemma}\label{lemma: Schur test}
	Let $X$ and $Y$ be $\sigma$-finite measure spaces with measures $\mathrm{d}x$ and $\mathrm{d}y$, respectively. Suppose that for some $C>0$ a measurable kernel $A:X\times Y\to\mathbb{C}$ satisfies
	\[
		\int_Y |A(x,y)|\,\mathrm{d}y\leq C,\quad
		\int_X |A(x,y)|\,\mathrm{d}x\leq C
	\]
	for almost every $x\in X$ and $y\in Y$, respectively. Then the operator
	\[
		(Af)(x)=\int_Y A(x,y)f(y)\,\mathrm{d}y
	\]
	satisfies $\|A\|_{L^2(Y)\to L^2(X)}\leq C$.
\end{lemma}

We first establish the coefficient estimate \eqref{eq:wavelet-decay}.

\begin{lemma}\label{lemma: wavelet coefficient decay}
	Under Assumptions~\ref{assumption: operator regularity} and~\ref{assumption: wavelet regularity}, every coefficient $c_j$ of type $\alpha_j^{(i_1,i_2)}$, $\beta_j^{(i)}$, or $\gamma_j^{(i)}$ satisfies
	\[
		|c_j(k_1,k_2)|\lesssim 2^{\lambda j}(1+\Delta_j(k_1,k_2))^{-d-M-\lambda}, \quad j\geq0, \quad k_1,k_2\in\Lambda_j.
	\]
\end{lemma}

\begin{proof}
	Each coefficient contains a wavelet on at least one side of the pairing. If it occurs only on the output side, we pass to the adjoint and interchange $k_1$ and $k_2$. Hence we can always assume that the input function is a wavelet. For either choice of operator, we write $K$ for its kernel and, in the pseudo-differential case, $\sigma$ for its symbol. For $|\alpha|=M$ and $x\ne y$, we claim that
	\[
		|\partial_y^\alpha K(x,y)|\lesssim |x-y|^{-d-|\alpha|-\lambda}.
	\]
	For Calder\'on-Zygmund operators this follows from \eqref{eq:cz-estimate} with $\lambda=0$. In the pseudo-differential case, choose a radial cutoff $\chi_0\in C_c^\infty(\mathbb{R}^d)$ that is nonincreasing in $|\xi|$, equals $1$ for $|\xi|\leq1$, and vanishes for $|\xi|\geq2$. Define
	\[
		\chi(\xi)=\chi_0(\xi)-\chi_0(2\xi), \quad
		\chi_\ell(\xi)=\chi(2^{-\ell}\xi), \quad \ell\geq1.
	\]
	For $\ell\geq1$, $\chi_\ell$ is supported in $2^{\ell-1}\leq|\xi|\leq2^{\ell+1}$. By telescoping, $\sum_{\ell\geq0}\chi_\ell\equiv 1$. Thus $K=\sum_{\ell\geq0}K_\ell$ in the sense of distributions, where
	\[
		K_\ell(x,y)=\sum_{k\in\mathbb{Z}^d}e^{2\pi\mathrm{i} k\cdot(x-y)}\chi_\ell(k)\sigma(x,k).
	\]

	We estimate the $y$-derivatives of $K_\ell$ through order $M$. For $|\alpha|\leq M$, set
	\[
		a_{\ell,\alpha}(x,\xi)=(-2\pi\mathrm{i}\xi)^\alpha\chi_\ell(\xi)\sigma(x,\xi).
	\]
	Then
	\[
		\partial_y^\alpha K_\ell(x,y)
		=\sum_{k\in\mathbb{Z}^d}e^{2\pi\mathrm{i} k\cdot(x-y)}a_{\ell,\alpha}(x,k).
	\]
	On the support of $\chi_\ell$ we have $1+|\xi|\asymp 2^\ell$. By the definition of $\chi_\ell$ and \eqref{eq:symbol-estimate}, for every multi-index $\beta$,
	\[
		|\partial_\xi^\beta\chi_\ell(\xi)|\lesssim 2^{-\ell|\beta|},\quad |\partial_\xi^\beta\sigma(x,\xi)|\lesssim 2^{\ell(\lambda-|\beta|)}.
	\]
	Thus, for any coordinate $1\leq i\leq d$ and $N\geq0$, the Leibniz rule gives
	\[
		|\partial_{\xi_i}^N a_{\ell,\alpha}(x,\xi)|\lesssim \sum_{n_1+n_2+n_3=N}2^{\ell(|\alpha|-n_1)}2^{-\ell n_2}2^{\ell(\lambda-n_3)}\lesssim 2^{\ell(|\alpha|+\lambda-N)}.
	\]
	Let $\mathbf e_i$ be the $i$th coordinate vector and define the forward difference in $k\in\mathbb{Z}^d$ by $\delta_i a(k)=a(k+\mathbf e_i)-a(k)$. For $N\geq1$,
	\[
		\delta_i^N a_{\ell,\alpha}(x,k)
		=\int_{[0,1]^N}\partial_{\xi_i}^N a_{\ell,\alpha}
		\bigl(x,k+(t_1+\cdots+t_N)\mathbf e_i\bigr)\,\mathrm{d}t.
	\]
	Hence $|\delta_i^N a_{\ell,\alpha}(x,k)|\lesssim 2^{\ell(|\alpha|+\lambda-N)}$. The support of this difference lies in the union of $N+1$ translates of the support of $\chi_\ell$. Each translate contains at most $C2^{\ell d}$ lattice points. In particular, when $N=0$,
	\[
		|\partial_y^\alpha K_\ell(x,y)|
		\leq\sum_{k\in\mathbb{Z}^d}|a_{\ell,\alpha}(x,k)|
		\lesssim 2^{\ell(d+|\alpha|+\lambda)}.
	\]

	To obtain decay away from the diagonal, let $z\in[-1/2,1/2]^d$ represent $x-y$ modulo $\mathbb{Z}^d$ and choose $i$ so that $|z_i|=\|z\|_\infty=|x-y|$. Shifting the summation gives
	\[
		\sum_k e^{2\pi\mathrm{i} k\cdot z}\delta_i a_{\ell,\alpha}(x,k)
		=(e^{-2\pi\mathrm{i} z_i}-1)\sum_k e^{2\pi\mathrm{i} k\cdot z}a_{\ell,\alpha}(x,k).
	\]
	Iterating this identity $N$ times yields
	\[
		|e^{-2\pi\mathrm{i} z_i}-1|^N|\partial_y^\alpha K_\ell(x,y)|\leq\sum_k|\delta_i^N a_{\ell,\alpha}(x,k)|\lesssim 2^{\ell(d+|\alpha|+\lambda-N)}.
	\]
	Since $|z_i|\leq1/2$, we have $|e^{-2\pi\mathrm{i} z_i}-1|=2|\sin(\pi z_i)|\geq4|x-y|$. For $2^\ell|x-y|>1$, 
	\[
		|\partial_y^\alpha K_\ell(x,y)|
		\lesssim 2^{\ell(d+|\alpha|+\lambda)}(2^\ell|x-y|)^{-N}.
	\]
	In this range $1+2^\ell|x-y|\leq 2\cdot 2^\ell|x-y|$. For $2^\ell|x-y|\leq1$, we use the direct bound. Combining the two estimates, we obtain
	\begin{equation}\label{eq:dyadic-kernel-estimate}
		|\partial_y^\alpha K_\ell(x,y)|
		\lesssim 2^{\ell(d+|\alpha|+\lambda)}(1+2^\ell|x-y|)^{-N}.
	\end{equation}

	Fix an $N>d+M+\lambda$. For $|\alpha|=M$, splitting the series gives
	\[
		\begin{aligned}
			|\partial_y^\alpha K(x,y)|
			&\lesssim \sum_{2^\ell|x-y|\leq1}2^{\ell(d+|\alpha|+\lambda)}
			+|x-y|^{-N}\sum_{2^\ell|x-y|>1}2^{\ell(d+|\alpha|+\lambda-N)}\\
			&\lesssim |x-y|^{-d-|\alpha|-\lambda}
			+|x-y|^{-N}|x-y|^{N-d-|\alpha|-\lambda} \lesssim |x-y|^{-d-|\alpha|-\lambda}.
		\end{aligned}
	\]
	This proves the claimed kernel bound.

	Let $u$ denote the scaling function $\varphi$ or a wavelet $\psi^{(i)}$ on the output side, and let $v$ denote the input wavelet. Write
	\[
		\widetilde u(x)=2^{jd/2}u(2^jx-k_1),\quad\widetilde v(y)=2^{jd/2}v(2^jy-k_2)
	\]
	for the functions on $\mathbb{R}^d$ before periodization. Set $x_0=2^{-j}k_1$ and $y_0=2^{-j}k_2$. Choose $A\geq1$ so that $[-A,A]^d$ contains the supports of $\varphi$ and $\psi^{(i)}$ for all $1\leq i\leq2^d-1$. Then
	\[
		\|x-x_0\|_\infty\leq A2^{-j},\quad\|y-y_0\|_\infty\leq A2^{-j}
	\]
	on the supports of $\widetilde u$ and $\widetilde v$, respectively. By the definition of the periodic distance,
	\[
		|x_0-y_0|
		=\min_{w\in\mathbb{Z}^d}\|2^{-j}(k_1-k_2)+w\|_\infty
		=2^{-j}\Delta_j(k_1,k_2).
	\]

	Suppose $\Delta_j(k_1,k_2)>4A$. For every $0\leq t\leq1$, let $y_t=y_0+t(y-y_0)$. Then
	\[
		\bigl||x-y_t|-2^{-j}\Delta_j(k_1,k_2)\bigr|\leq\|x-x_0\|_\infty+\|y_t-y_0\|_\infty\leq 2A2^{-j}.
	\]
	In particular, $|x-y_t|\asymp 2^{-j}\Delta_j(k_1,k_2)$ along the entire segment. Hence, a sufficiently large separation between $k_1$ and $k_2$ ensures that the corresponding supports of $\widetilde u$ and $\widetilde v$ are well separated. Extend $K$ periodically in each variable. We have
	\[
		|c_j(k_1,k_2)|
		=\left|\int_{\mathbb{R}^d}\overline{\widetilde u(x)}
		\int_{\mathbb{R}^d}K(x,y)\widetilde v(y)\,\mathrm{d}y\,\mathrm{d}x\right|.
	\]
	Working on $\mathbb{R}^d$ allows us to apply \eqref{eq:vanishing-moments}. Indeed, for $|\alpha|<M$,
	\[
		\int_{\mathbb{R}^d}(y-y_0)^\alpha\widetilde v(y)\,\mathrm{d}y
		=2^{-j(d/2+|\alpha|)}\int_{\mathbb{R}^d}z^\alpha v(z)\,\mathrm{d}z=0.
	\]
	Take the Taylor polynomial
	\[
		\mathcal P_x(y)=\sum_{|\alpha|<M}
		\frac{\partial_y^\alpha K(x,y_0)}{\alpha!}(y-y_0)^\alpha.
	\]
	By the kernel bound along the segment,
	\[
		|K(x,y)-\mathcal P_x(y)|\lesssim \|y-y_0\|_\infty^M\sup_{\substack{0\leq t\leq1 \\ |\alpha|=M}}|\partial_y^\alpha K(x,y_t)|\lesssim 2^{-jM}(2^{-j}\Delta_j(k_1,k_2))^{-d-M-\lambda}.
	\]
	Since $\|\widetilde u\|_{L^1(\mathbb{R}^d)}=2^{-jd/2}\|u\|_{L^1(\mathbb{R}^d)}$ and the same identity holds for $\widetilde v$, we have
	\[
		|c_j(k_1,k_2)|\lesssim 2^{-jd}2^{-jM}\bigl(2^{-j}\Delta_j(k_1,k_2)\bigr)^{-d-M-\lambda}\lesssim 2^{\lambda j}(1+\Delta_j(k_1,k_2))^{-d-M-\lambda}.
	\]

	It remains to consider $\Delta_j(k_1,k_2)\leq4A$. In this case $(1+\Delta_j(k_1,k_2))^{-d-M-\lambda}$ is bounded below by $(1+4A)^{-d-M-\lambda}$, so it suffices to prove $|c_j(k_1,k_2)|\lesssim2^{\lambda j}$.

	If $\lambda\geq0$, we return to the original pairing $c_j(k_1,k_2)=\langle u,Tv\rangle$, where $u$ and $v$ now denote the periodized basis functions. Since $v\in V_{j+1}$, the mapping property of $T$ and the inverse estimate on $V_{j+1}$ \cite[Theorem 3.4.1]{Cohen2000Wavelet} give
	\[
		|\langle u,Tv\rangle|\leq\|u\|_{L^2}\|Tv\|_{L^2}\leq\|T\|\|u\|_{L^2}\|v\|_{H^\lambda}\lesssim 2^{(j+1)\lambda}\|u\|_{L^2}\|v\|_{L^2}\lesssim 2^{\lambda j}.
	\]

	If $\lambda<0$, let $c_{j,\ell}$ be the coefficient obtained by replacing $K$ with $K_\ell$. Taking $|\alpha|=0$ in \eqref{eq:dyadic-kernel-estimate}, we obtain
	\[
		\int_{\mathbb{T}^d}|K_\ell(x,y)|\,\mathrm{d}y\lesssim 2^{\ell(d+\lambda)}\int_{[-1/2,1/2]^d}(1+2^\ell\|z\|_\infty)^{-N}\,\mathrm{d}z\lesssim 2^{\ell\lambda},
	\]
	since $N>d$. The same estimate holds when integrating in $x$ for fixed $y$. By Lemma~\ref{lemma: Schur test}, the operator with kernel $K_\ell$ has $L^2$ operator norm at most $C2^{\ell\lambda}$. Thus $|c_{j,\ell}|\lesssim 2^{\ell\lambda}$. Since $\lambda<0$, the series of these operators converges absolutely in operator norm. Its sum agrees with $T$ or $T^*$ on trigonometric polynomials and hence on $L^2$ by density. In particular, $|c_j(k_1,k_2)|\leq\sum_{\ell\geq0}|c_{j,\ell}|$. For $\ell>j$,
	\[
		\sum_{\ell>j}|c_{j,\ell}|\lesssim\sum_{\ell>j}2^{\ell\lambda}\lesssim 2^{\lambda j}.
	\]
	For $\ell\leq j$, we exploit the vanishing moments of the input wavelet. Each $K_\ell$ is smooth even on the diagonal, so we can subtract its Taylor polynomial at $y_0$ as above without any separation of the supports. Using \eqref{eq:dyadic-kernel-estimate} with $|\alpha|=M$, we have
	\[
		|c_{j,\ell}|\lesssim 2^{-jd}2^{-jM}\max_{|\alpha|=M}\sup_{x,y}|\partial_y^\alpha K_\ell(x,y)| \lesssim2^{\lambda j}2^{-(j-\ell)(d+M+\lambda)}.
	\]
	Hence $\sum_{\ell\leq j}|c_{j,\ell}|\lesssim 2^{\lambda j}$. Combining the two estimates completes the proof.
\end{proof}

We then prove the compression estimate \eqref{equation: compressed operator error}.

\begin{lemma}\label{lemma: compression error}
	Under Assumptions~\ref{assumption: operator regularity} and~\ref{assumption: wavelet regularity}, the compressed operator $T_J^B$ satisfies
	\[
		\|T_J-T_J^B\|_{L^2(\mathbb{T}^d)\to L^2(\mathbb{T}^d)}
		\lesssim \kappa_J\,2^{\lambda_+J}B^{-\mu}, \quad J,B\geq1.
	\]
\end{lemma}

\begin{proof}
	For $0\leq j<J$, let $R_j$ denote the matrix formed by the entries discarded from any one of the blocks
	$\alpha_j^{(i_1,i_2)}$, $\beta_j^{(i)}$, or $\gamma_j^{(i)}$. Then
	\[
		R_j(k_1,k_2)=c_j(k_1,k_2)\,\mathbf{1}_{\{\Delta_j(k_1,k_2)>B\}}.
	\]
	Fix $k_1$. For each $k_2\in\Lambda_j$, choose the representative $v$ of $k_1-k_2$ modulo $2^j\mathbb{Z}^d$ in $[-2^{j-1},2^{j-1})^d$. Then $\|v\|_\infty=\Delta_j(k_1,k_2)$. For $n\geq1$,
	\[
		\#\{v\in\mathbb{Z}^d:\|v\|_\infty=n\}
		=(2n+1)^d-(2n-1)^d\lesssim n^{d-1}.
	\]
	Applying \eqref{eq:wavelet-decay}, we obtain
	\[
		\sum_{k_2\in\Lambda_j}|R_j(k_1,k_2)|\lesssim 2^{\lambda j}\sum_{n>B}n^{-1-M-\lambda}\lesssim 2^{\lambda j}B^{-(M+\lambda)}.
	\]
	Fixing $k_2$ gives the same bound. Lemma~\ref{lemma: Schur test} then yields $\|R_j\|_{\ell^2\to\ell^2}\lesssim 2^{\lambda j}B^{-(M+\lambda)}$.

	Let $E_j$ be the operator on $V_{j+1}$ formed from all the discarded blocks at scale $j$, extended by zero on $V_{j+1}^\perp$. Each row or column of the full matrix of $E_j$ combines at most $2^d$ rows or columns of the individual blocks. Applying Lemma~\ref{lemma: Schur test} gives
	\[
		\|E_j\|_{L^2\to L^2}\lesssim 2^{\lambda j}B^{-(M+\lambda)}.
	\]
	Each discarded block involves $W_j$ on at least one side, so $P_jE_jP_j=0$. Consequently,
	\[
		E_j= P_{j+1}E_jP_{j+1} = (P_j+Q_j)E_j(P_j+Q_j) = Q_jE_j+P_jE_jQ_j.
	\]
	The first term has range in $W_j$, and the adjoint of the second term also has range in $W_j$. Since the spaces $W_j$ are mutually orthogonal, for every $g\in L^2(\mathbb{T}^d)$ we obtain
	\[
		\begin{aligned}
			\bigg\|\sum_{j=0}^{J-1}Q_jE_jg\bigg\|_{L^2}^2
			&=\sum_{j=0}^{J-1}\|Q_jE_jg\|_{L^2}^2
			\leq\|g\|_{L^2}^2\sum_{j=0}^{J-1}\|E_j\|_{L^2\to L^2}^2,\\
			\bigg\|\sum_{j=0}^{J-1}Q_jE_j^*P_jg\bigg\|_{L^2}^2
			&=\sum_{j=0}^{J-1}\|Q_jE_j^*P_jg\|_{L^2}^2
			\leq\|g\|_{L^2}^2\sum_{j=0}^{J-1}\|E_j\|_{L^2\to L^2}^2.
		\end{aligned}
	\]
	No entries are discarded when $2^{j-1}\leq B$. Thus $E_j=0$ at these $j$, and we have
	\[
		\begin{aligned}
			\|T_J-T_J^B\|_{L^2\to L^2}
			&\leq\bigg\|\sum_{j=0}^{J-1}Q_jE_j\bigg\|_{L^2\to L^2}
			+\bigg\|\sum_{j=0}^{J-1}Q_jE_j^*P_j\bigg\|_{L^2\to L^2}\\
			&\leq2\bigg(\sum_{j=0}^{J-1}\|E_j\|_{L^2\to L^2}^2\bigg)^{1/2} \lesssim B^{-(M+\lambda)}
			\bigg(\sum_{\substack{0\leq j<J\\2^{j-1}>B}}2^{2\lambda j}\bigg)^{1/2}.
		\end{aligned}
	\]
	For $\lambda>0, \lambda=0$ and $\lambda<0$, the sum is bounded by $C 2^{2\lambda J}, J$ and $C(2B)^{2\lambda}$, respectively. The proof is then finished. 
\end{proof}

We now combine the compression bound with the following truncation estimate to bound the discretized population risk.

\begin{lemma}\label{lemma: truncation and compression}
	Suppose that Assumptions~\ref{assumption: input regularity}, \ref{assumption: operator regularity}, and~\ref{assumption: wavelet regularity} hold. Then there exists a constant $C_1>0$, such that for all $J,B\geq1$ and $f \in \operatorname{supp}\rho$,
	\begin{equation}\label{equation: truncation compression coefficient bound}
		\|\mathcal{E}_J((T-T_J)f)\|_2+\|\mathcal{E}_J((T_J-T_J^B)f)\|_2
		\leq C_1R\left(2^{-Jm}+\kappa_J\,2^{\lambda_+J}B^{-\mu}\right).
	\end{equation}
	Moreover,
	\begin{equation}\label{equation: truncation compression risk bound}
		\mathcal{R}_J(\mathbf{T}_J^B)\leq 2C_1^2R^2\left(2^{-2Jm}+\kappa_J^2\,2^{2\lambda_+J}B^{-2\mu}\right).
	\end{equation}
\end{lemma}

\begin{proof}
	By the orthonormality of the scaling basis,
	\[
		\|\mathcal{E}_J(Tf) - \mathcal{E}_J(T_Jf)\|_2 = \|P_J((T-T_J)f)\|_{L^2(\mathbb{T}^d)} \leq \|T(I-P_J)f\|_{L^2(\mathbb{T}^d)}.
	\]
	The $M$ vanishing moments in \eqref{eq:vanishing-moments} give the standard projection estimate \cite[Theorem 3.3.2, Corollary 3.3.1]{Cohen2000Wavelet}
	\begin{equation}\label{eq:projection-order}
		\|(I-P_j)g\|_{L^2(\mathbb{T}^d)}
		\leq C\,2^{-j(t\land M)}\|g\|_{H^t(\mathbb{T}^d)},\quad t\geq0.
	\end{equation}
	If $\lambda>0$, since $Q_jf=P_{j+1}(I-P_j)f\in V_{j+1}$, the inverse estimate \cite[Theorem 3.4.1]{Cohen2000Wavelet} on $V_{j+1}$ and \eqref{eq:projection-order} yield
	\[
		\|Q_jf\|_{H^\lambda}\lesssim 2^{(j+1)\lambda}\|Q_jf\|_{L^2}\leq 2^{(j+1)\lambda}\|(I-P_j)f\|_{L^2}\lesssim 2^{-j((r\land M)-\lambda)}\|f\|_{H^r}.
	\]
	As $r\land M>\lambda$, the expansion $(I-P_J)f=\sum_{j\geq J}Q_jf$ converges in $H^\lambda$. Summing the series and using $T:H^\lambda(\mathbb{T}^d)\to L^2(\mathbb{T}^d)$, we obtain
	\[
		\begin{aligned}
			\|T(I-P_J)f\|_{L^2(\mathbb{T}^d)}
			&\leq \|T\|\|(I-P_J)f\|_{H^\lambda(\mathbb{T}^d)} \\
			&\leq C\|T\|\cdot2^{-J((r\land M)-\lambda)}
			\|f\|_{H^r(\mathbb{T}^d)} \leq CR\|T\|\cdot2^{-Jm}.
		\end{aligned}
	\]
	If $\lambda\leq0$, by duality, the orthogonality of $P_J$, and \eqref{eq:projection-order} with $t=r$ and $t=-\lambda$,
	\[
		\begin{aligned}
			\|T(I-P_J)f\|_{L^2(\mathbb{T}^d)}
			&\leq \|T\|\|(I-P_J)f\|_{H^\lambda(\mathbb{T}^d)} \\
			&=\|T\|\sup_{\|g\|_{H^{-\lambda}(\mathbb{T}^d)}\leq1}
			|\langle (I-P_J)f,(I-P_J)g\rangle| \\
			&\leq \|T\|\|(I-P_J)f\|_{L^2(\mathbb{T}^d)}
			\sup_{\|g\|_{H^{-\lambda}(\mathbb{T}^d)}\leq1}
			\|(I-P_J)g\|_{L^2(\mathbb{T}^d)} \\
			&\leq CR\|T\|\,2^{-J(r\land M)}2^{J\lambda}
			\leq CR\|T\|\cdot2^{-Jm}.
		\end{aligned}
	\]
	Thus in both cases
	\[
		\|\mathcal{E}_J(Tf)-\mathcal{E}_J(T_Jf)\|_2 \leq CR\|T\| \cdot 2^{-Jm}.
	\]

	Both $T_J$ and $T_J^B$ have range in $V_J$, on which $\mathcal E_J$ is an isometry. By Lemma~\ref{lemma: compression error},
	\[
		\|\mathcal E_J((T_J-T_J^B)f)\|_2=\|(T_J-T_J^B)f\|_{L^2}\lesssim R\,\kappa_J\,2^{\lambda_+J}B^{-\mu}.
	\]
	Combining the two estimates gives \eqref{equation: truncation compression coefficient bound}. The risk estimate \eqref{equation: truncation compression risk bound} follows by the identity $\mathbf{T}^B_{J}(\mathcal{E}_J(f)) = \mathcal{E}_J(T_J^Bf)$. This proves the lemma.
\end{proof}

The next lemma bounds the original population risk by the discretized risk.

\begin{lemma}\label{lemma: population risk controlled by discrete risk}
	Under Assumptions~\ref{assumption: input regularity}, \ref{assumption: operator regularity}, and~\ref{assumption: wavelet regularity}, there exists a constant $C_2>0$, depending only on $T$, the wavelets, and $r$, such that for every $F:\mathbb{R}^{N_J} \to \mathbb{R}^{N_J}$,
	\begin{equation}\label{equation: population risk by discrete risk}
		\mathcal{R}(F) \leq \mathcal{R}_J(F) + C_2R^2 \cdot 2^{-2Jm}.
	\end{equation}
\end{lemma}

\begin{proof}
	Observe that
	\[
		\mathcal{D}_J(F(\mathcal{E}_J(f)))-P_JTf\in V_J,
		\quad
		(I-P_J)Tf\in V_J^\perp.
	\]
	This orthogonality gives
	\[	
		\begin{aligned}
			\|\mathcal{D}_J(F(\mathcal{E}_J(f))) - T f\|_{L^2(\mathbb{T}^d)}^2
			={}& \|\mathcal{D}_J(F(\mathcal{E}_J(f))) - P_JTf\|_{L^2(\mathbb{T}^d)}^2
			+\|(I-P_J)Tf\|_{L^2(\mathbb{T}^d)}^2 \\
			={}& \|F(\mathcal{E}_J(f)) - \mathcal{E}_J(Tf)\|_2^2
			+\|(I-P_J)Tf\|_{L^2(\mathbb{T}^d)}^2.
		\end{aligned}
	\]
	Applying \eqref{eq:projection-order} to $Tf$ with $t=r-\lambda$ and using $T:H^r(\mathbb{T}^d)\to H^{r-\lambda}(\mathbb{T}^d)$, we obtain
	\[
		\|(I-P_J)Tf\|_{L^2(\mathbb{T}^d)}\leq C \cdot 2^{-J((r-\lambda)\land M)}\|Tf\|_{H^{r-\lambda}(\mathbb{T}^d)}\leq CR\|T\|\cdot2^{-Jm}.
	\]
	Integrating the orthogonal decomposition over $\rho$ proves \eqref{equation: population risk by discrete risk}.
\end{proof}

\section{Statistical Analysis}\label{section: Statistical Analysis}

We bound the statistical error in \eqref{equation: BCRNet error decomposition} by counting the sign patterns of the squared loss. 

\begin{lemma}\label{lemma: statistical error}
	Under Assumptions~\ref{assumption: input regularity}, \ref{assumption: operator regularity}, and~\ref{assumption: wavelet regularity}, let $\mathcal S$ be the number of free parameters in $\mathcal F=\mathcal F(J,B,S,Q)$. For every $n\geq 3$ and $t\in(0,1)$, with probability at least $1-t$,
	\begin{equation}\label{equation: statistical theorem bound}
		\mathcal R_J(F_{J,n}) \leq 2\inf_{F\in\mathcal F}\mathcal R_J(F)+\frac{CR^2(Q^2+\|T\|^2)}{n}\left(\mathcal S\log(enJ)+\log\frac{8}{t}\right),
	\end{equation}
	where $C$ is an absolute constant. In particular, if $\mathbf{T}_J^B\in\mathcal F$, the infimum can be replaced by $\mathcal R_J(\mathbf{T}_J^B)$.
\end{lemma}

\begin{proof}
	Let $\rho_n=n^{-1}\sum_{i=1}^n\delta_{f_i}$ be the empirical distribution of the input functions. For $F_\theta\in\mathcal F$, define
	\[
		\ell_\theta(f)=\|F_\theta(\mathcal E_J(f))-\mathcal E_J(Tf)\|_2^2.
	\]
	Then
	\[
		\mathbb E_{\rho}\ell_\theta(f)=\mathcal R_J(F_\theta),\quad
		\mathbb E_{\rho_n}\ell_\theta(f)=\mathcal R_{J,n}(F_\theta).
	\]
	For every $f\in\operatorname{supp}\rho$, we have $\|\mathcal E_J(f)\|_2\leq R$ and $\|\mathcal E_J(Tf)\|_2\leq R\|T\|$. Since $\|F_\theta\|_{2\to 2}\leq Q$, it follows that
	\[
		0\leq \ell_\theta(f)\leq H,\quad H:=2R^2(Q^2+\|T\|^2).
	\]
	Consider the sets
	\[
		A_{\theta,u}:=\{f\in\operatorname{supp}\rho:\ell_\theta(f)>u\},\quad
		\mathcal A:=\{A_{\theta,u}:F_\theta\in\mathcal F,\ 0\leq u\leq H\}.
	\]
	For each $k\geq 1$, define the growth function of $\mathcal A$ by
	\[
		\Pi_{\mathcal A}(k):=
		\max_{f_1,\ldots,f_k\in\operatorname{supp}\rho}
		\left|\left\{\big(\mathbf 1_A(f_1),\ldots,\mathbf 1_A(f_k)\big):A\in\mathcal A\right\}\right|.
	\]

	Fix an input $f \in \operatorname{supp}\rho$ and an output coordinate of $F_\theta(\mathcal E_J(f))$. Since every layer in BCR-Net is linear and each free parameter appears in exactly one layer, the corresponding scalar output is a polynomial in $\theta$ of degree at most $2J+1$: every factor can come from $2J$ convolutional layers and one locally connected layer.  Thus for any fixed $f_1,\ldots,f_{2n}\in\operatorname{supp}\rho$, the polynomials
	\[
		p_i(\theta,u)=\ell_\theta(f_i)-u, \quad 1\leq i\leq 2n,
	\]
	have degree at most $4J+2$ in $\mathcal S+1$ variables including the threshold $u$. For $2n\geq\mathcal S+1$, \cite[Theorem~8.3]{Anthony1999Neural} gives
	\[
		\Pi_{\mathcal A}(2n)\leq
		2\left(\frac{4en(4J+2)}{\mathcal S+1}\right)^{\mathcal S+1}.
	\]
	For $2n<\mathcal S+1$, we use $\Pi_{\mathcal A}(2n)\leq 2^{2n}$. Hence in both cases
	\begin{equation}\label{equation: loss growth}
		\log\Pi_{\mathcal A}(2n)\lesssim\mathcal S\log(enJ).
	\end{equation}

	We apply the relative deviation bounds in \cite[Corollary~1, (13)--(14)]{Cortes2019Relative} to the class $\{\mathbf 1_A:A\in\mathcal A\}$ with the auxiliary binary label $y$ fixed at zero and failure probability $t/2$ for each bound. By a union bound, with probability at least $1-t$, every $A\in\mathcal A$ satisfies
	\[
		|\rho(A)-\rho_n(A)|\leq 2\sqrt{\max\{\rho(A),\rho_n(A)\}}\sqrt{\frac{\log\Pi_{\mathcal A}(2n)+\log(8/t)}{n}}.
	\]
	We then obtain
	\[
		\sup_{A\in\mathcal A}\left|\sqrt{\rho(A)}-\sqrt{\rho_n(A)}\right|
		\leq 2\sqrt{\frac{\log\Pi_{\mathcal A}(2n)+\log(8/t)}{n}}.
	\]
	Note that
	\[
		\mathbb E_{\rho}\ell_\theta(f)=\int_0^H \rho(A_{\theta,u})\,\mathrm{d}u,\quad \mathbb E_{\rho_n}\ell_\theta(f)=\int_0^H \rho_n(A_{\theta,u})\,\mathrm{d}u.
	\]
	The triangle inequality yields, uniformly over $F_\theta\in\mathcal F$,
	\[
		\begin{aligned}
			\left|\sqrt{\mathcal R_J(F_\theta)}-\sqrt{\mathcal R_{J,n}(F_\theta)}\right|
			&\leq\left(\int_0^H
			\left|\sqrt{\rho(A_{\theta,u})}-\sqrt{\rho_n(A_{\theta,u})}\right|^2
			\,\mathrm{d}u\right)^{1/2}\\
			&\leq 2\sqrt{\frac{H}{n}\left(\log\Pi_{\mathcal A}(2n)+\log\frac{8}{t}\right)}.
		\end{aligned}
	\]
	For every $F\in\mathcal F$, empirical risk minimization gives $\mathcal R_{J,n}(F_{J,n})\leq\mathcal R_{J,n}(F)$. Applying the preceding bound to both $F_{J,n}$ and $F$ yields
	\[
		\sqrt{\mathcal R_J(F_{J,n})}
		\leq \sqrt{\mathcal R_J(F)}+4\sqrt{\frac{H}{n}\left(\log\Pi_{\mathcal A}(2n)+\log\frac{8}{t}\right)}.
	\]
	Squaring gives
	\[
		\mathcal R_J(F_{J,n})\leq 2\mathcal R_J(F)
		+\frac{32H}{n}\left(\log\Pi_{\mathcal A}(2n)+\log\frac{8}{t}\right).
	\]
	Taking the infimum over $F\in\mathcal F$ and applying \eqref{equation: loss growth} proves \eqref{equation: statistical theorem bound}.
\end{proof}

\begin{proof}[Proof of Theorem~\ref{theorem: main result}]
	We first verify that the choice $Q\asymp 2^{\lambda_+J}$ is sufficient to include the exact compressed realization $\mathbf{T}_J^B$ in $\mathcal{F}(J,B,S,Q)$. For $\lambda>0$, we use the inverse estimate on $V_J$ \cite[Theorem 3.4.1]{Cohen2000Wavelet}. For $\lambda\leq0$, we use the embedding $L^2(\mathbb{T}^d)\subset H^\lambda(\mathbb{T}^d)$. In both cases, for $v\in V_J$,
	\[
		\|v\|_{H^\lambda(\mathbb{T}^d)}\leq C\,2^{\lambda_+J}\|v\|_{L^2(\mathbb{T}^d)}.
	\]
	Hence
	\[
		\begin{aligned}
			\|T_J\|_{L^2\to L^2}
			&\leq \sup_{v\in V_J,\ \|v\|_{L^2}\leq1}\|Tv\|_{L^2}
			\leq C\,2^{\lambda_+J}.
		\end{aligned}
	\]
	Under the choices of $J$ and $B$ in Theorem~\ref{theorem: main result}, $\kappa_J B^{-\mu}$ is bounded. Thus \eqref{equation: compressed operator error} gives
	\[
		\|T_J^B\|_{L^2\to L^2}\lesssim 2^{\lambda_+J}(1+\kappa_J B^{-\mu})\lesssim 2^{\lambda_+J}.
	\]
	Since $\mathbf{T}_J^B$ is the matrix realization of $T_J^B$ in the orthonormal scaling basis of $V_J$, we have $\|\mathbf{T}_J^B\|_{2\to2}\leq C\,2^{\lambda_+J}$.

	By Lemma~\ref{lemma: truncation and compression}, Lemma~\ref{lemma: population risk controlled by discrete risk}, and Lemma~\ref{lemma: statistical error}, with probability at least $1-t$,
	\[
		\mathcal R(F_{J,n})\lesssim 2^{-2Jm}+\kappa_J^2\,2^{2\lambda_+J}B^{-2\mu}+\frac{2^{2\lambda_+J}}{n}\left(\mathcal S\log(enJ)+\log\frac{8}{t}\right).
	\]
	Since $J\asymp\log n$ and $\kappa_J^2\leq J$, the chosen $J$ and $B$ give
	\[
		2^{-2Jm}+\kappa_J^2\,2^{2\lambda_+J}B^{-2\mu}
		\lesssim (1+\kappa_J^2)n^{-a}\lesssim n^{-a}\log^b n.
	\]
	Without translation invariance, $c=ad(\mu+m+\lambda_+)/(2\mu m)$, so \eqref{equation: BCRNet parameter count} gives
	\[
		\mathcal S\lesssim JS^d+2^{Jd}B^d
		\lesssim \log n+n^c\lesssim n^c.
	\]
	With translation invariance and shared weights, $c=ad(m+\lambda_+)/(2\mu m)$, so \eqref{equation: BCRNet parameter count if translation invariant} gives
	\[
		\mathcal S\lesssim JS^d+JB^d\lesssim n^c\log n.
	\]
	Thus $\mathcal S\log(enJ)\lesssim n^c\log^b n$ in both cases. Taking $t=\exp(-n^c\log^b n)$ and using $c=1-a(m+\lambda_+)/m$, we obtain
	\[
		\frac{2^{2\lambda_+J}}{n}\,n^c\log^b n
		\asymp n^{a\lambda_+/m+c-1}\log^b n
		=n^{-a}\log^b n.
	\]
	This proves \eqref{equation: main generalization bound}.
\end{proof}

\section{Numerical Experiments}\label{section: Numerical Experiments}

We now present numerical experiments for the BCR-Net architecture to examine the dependence on the parameters in Theorem~\ref{theorem: main result}.

\subsection{Setup}\label{subsection: Setup}
All our experiments are performed on $\mathbb{T}^d$ for $d=1, 2$. Two representative operators are considered: the translation invariant operators
\[
	T_{\mathrm{TI}}f =
	\begin{cases}
		\partial_{x_1}^2 (I-\Delta)^{-1}f, & d=1,\\
		(\partial_{x_1}^2-\partial_{x_2}^2)(I-\Delta)^{-1}f, & d=2,
	\end{cases}
\]
and the non-translation invariant operators 
\[
	T_{\mathrm{NTI}}f=\nabla\cdot\big(A(x)\nabla (I-\Delta)^{-1}f\big).
\]
When $d=1$, we set
\[
	A(x)=0.95+0.45\sin(2\pi x)+0.2\cos(4\pi x).
\]
When $d=2$, we set the diagonal entries of $A$ to zero and take
\[
	A_{12}(x_1,x_2)=A_{21}(x_1,x_2)
	=0.85+0.3\sin(2\pi(x_1+x_2))+0.2\cos(2\pi(x_1-x_2)).
\]
As discussed in Section~\ref{subsection: The BCR-Net Architecture}, the sparse operator block of BCR-Net is represented by locally connected layers in the non-translation invariant case and by convolutional layers in the translation invariant case.

We consider input functions with regularity $r \in \{1,2,3,4\}$ by sampling
\[
	\widetilde f(x) = \sum_{k\in\Lambda_{\mathrm{ref}}}\xi_k(1+4\pi^2 |k|^2)^{-\frac{r+d/2+\tau}{2}}e^{2\pi i k\cdot x},
\]
where $\tau=0.5$ is a small smoothness margin, $\Lambda_{\mathrm{ref}}$ is the finite frequency set associated with the reference grid, and the coefficients $\xi_k$ are standard Gaussian random variables satisfying the conjugate symmetry condition $\xi_{-k}=\overline{\xi_k}$ so that $\widetilde f$ is real-valued. This is the spectral truncation of the Gaussian random field $\widetilde f\sim\mathcal{N}(0,(I-\Delta)^{-r-d/2-\tau})$, which belongs to $H^r(\mathbb{T}^d)$ almost surely. We then center and normalize $\widetilde f$ to obtain the final input sample $f$.

The reference grids are $N_{\mathrm{ref}} = 128$ points (level $J_{\mathrm{ref}} = 7$) for $d = 1$ and $N_{\mathrm{ref}} = 64^2$ points (level $J_{\mathrm{ref}} = 6$) for $d = 2$. Both test operators have order zero, so we take $M\in\{1,2,3,4\}$ and use tensor-product Daubechies wavelets $\mathrm{db}M$. The training sizes are $n \in \{32,64,128,256,512,1024,2048\}$. For each configuration, five independent training sets are used and the test set contains $4096$ fixed samples. The network is trained by Adam \cite{Kingma2015Adam} with initial learning rate $10^{-3}$, batch size $32$, and $100$ epochs. 

Theorem~\ref{theorem: main result} uses a discretization level $J$ and bandwidth $B$ that increase with $n$. In experiments, we choose $J$ and $B$ by a monotone schedule depending on the training size $n$, the input regularity $r$, and the number $M$ of vanishing moments. Specifically, define an auxiliary score
\[
	s=\frac{1}{2} \cdot \frac{\log_2 n-\log_2 32}{\log_2 2048-\log_2 32}+\frac{1}{4} \cdot \frac{r-1}{3}+\frac{1}{4} \cdot \frac{M-1}{3}.
\]
Then the level and bandwidth are chosen as
\[
	J =
	\begin{cases}
		3+\mathrm{round}(3s), & d=1,\\
		3+\mathrm{round}(2s), & d=2,
	\end{cases}
	\quad
	B = M+\mathrm{round}(Ms).
\]
Therefore $J \in \{3, 4, 5, 6\}$ for $d = 1$, $J \in \{3, 4, 5\}$ for $d = 2$, and $M\leq B\leq2M$.

Let $\{x_\ell\}_{\ell=1}^{N_{\mathrm{ref}}}$ be the reference grid. We report the discrete test risk
\[
	\widehat{\mathcal{R}}_{\mathrm{test}}(F) =\frac{1}{N_{\mathrm{test}}}\sum_{i=1}^{N_{\mathrm{test}}}\frac{1}{N_{\mathrm{ref}}}\sum_{\ell=1}^{N_{\mathrm{ref}}}\left|\mathcal{D}_J(F(\mathcal{E}_J(f_i)))(x_\ell)-Tf_i(x_\ell)\right|^2.
\]
For each choice of operator, $d$, $r$, and $M$, let $\overline{\mathcal R}_{\mathrm{test}}(n)$ denote the mean test risk over the five runs at training size $n$. We normalize this mean by the logarithmic factor in \eqref{equation: main generalization bound} and fit
\[
	\log_2\left(\frac{\overline{\mathcal R}_{\mathrm{test}}(n)}{(\log_2 n)^b}\right)
	\approx -\hat a\,\log_2 n+c,
\]
where $b=1$ for the non-translation invariant operator and $b=2$ for the translation invariant operator. We estimate the empirical exponent $\hat a$ by ordinary least squares over the seven training sizes. Since Theorem~\ref{theorem: main result} is a nonasymptotic upper bound, the theoretical rate $a$ is a conservative benchmark compared with the empirical rate $\hat{a}$. We therefore focus on the qualitative dependence of $\hat{a}$ on $r$, $M$, and $d$.

\begin{figure}[htb]
	\centering
	\includegraphics[width=\textwidth]{\detokenize{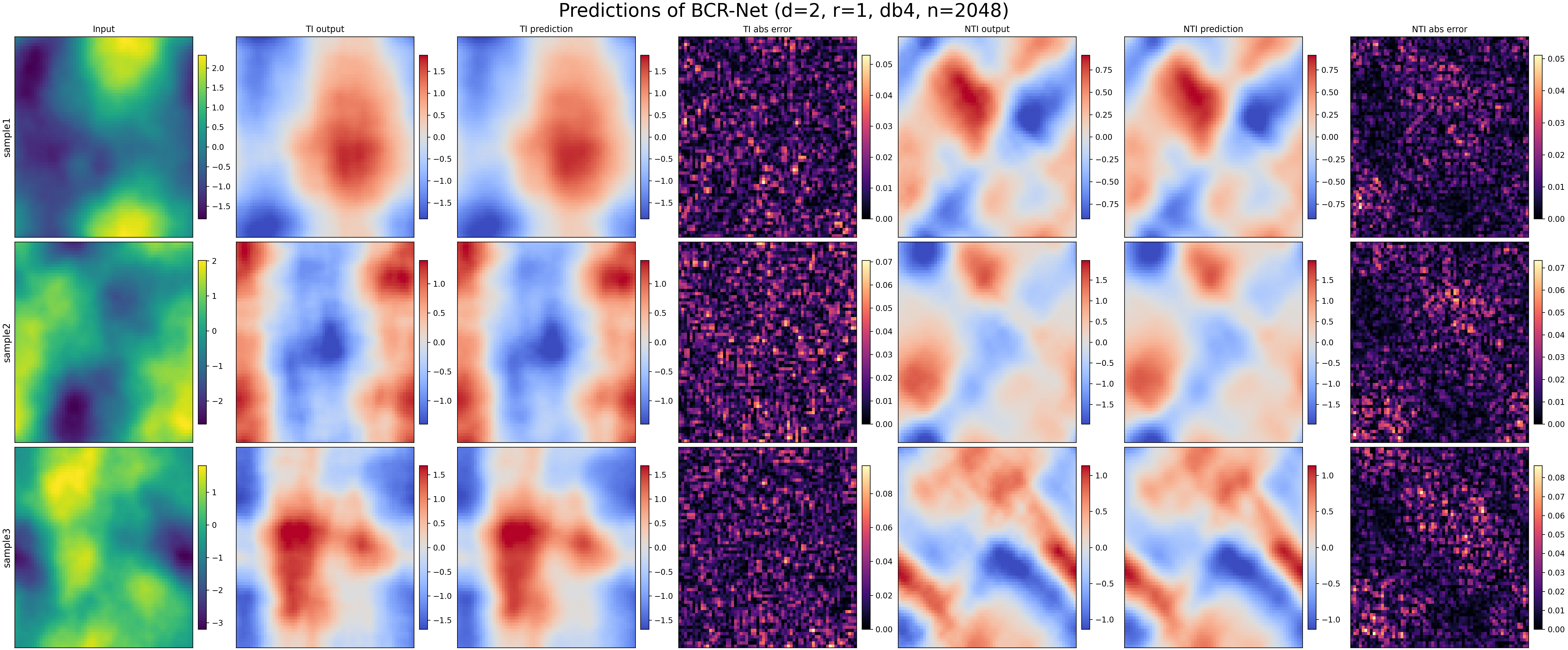}}
	\caption{BCR-Net predictions for $d=2$, $r=1$, $\mathrm{db}4$, and $n=2048$. Each row is a different test sample. The columns show the input, reference output, BCR-Net prediction, and absolute error for the translation invariant and non-translation invariant operators.}
	\label{fig:bcrnet-three-samples-d2-db4-r1-n2048}
\end{figure}

As a pointwise visualization, Figure~\ref{fig:bcrnet-three-samples-d2-db4-r1-n2048} shows the BCR-Net predictions for the two-dimensional case with $r=1$, $\mathrm{db}4$, and $n=2048$.

\subsection{Empirical Learning Rates}\label{subsection: Empirical Learning Rates}

\begin{figure}[h!]
	\centering
	\subfloat{%
		\includegraphics[width=0.8\textwidth]{\detokenize{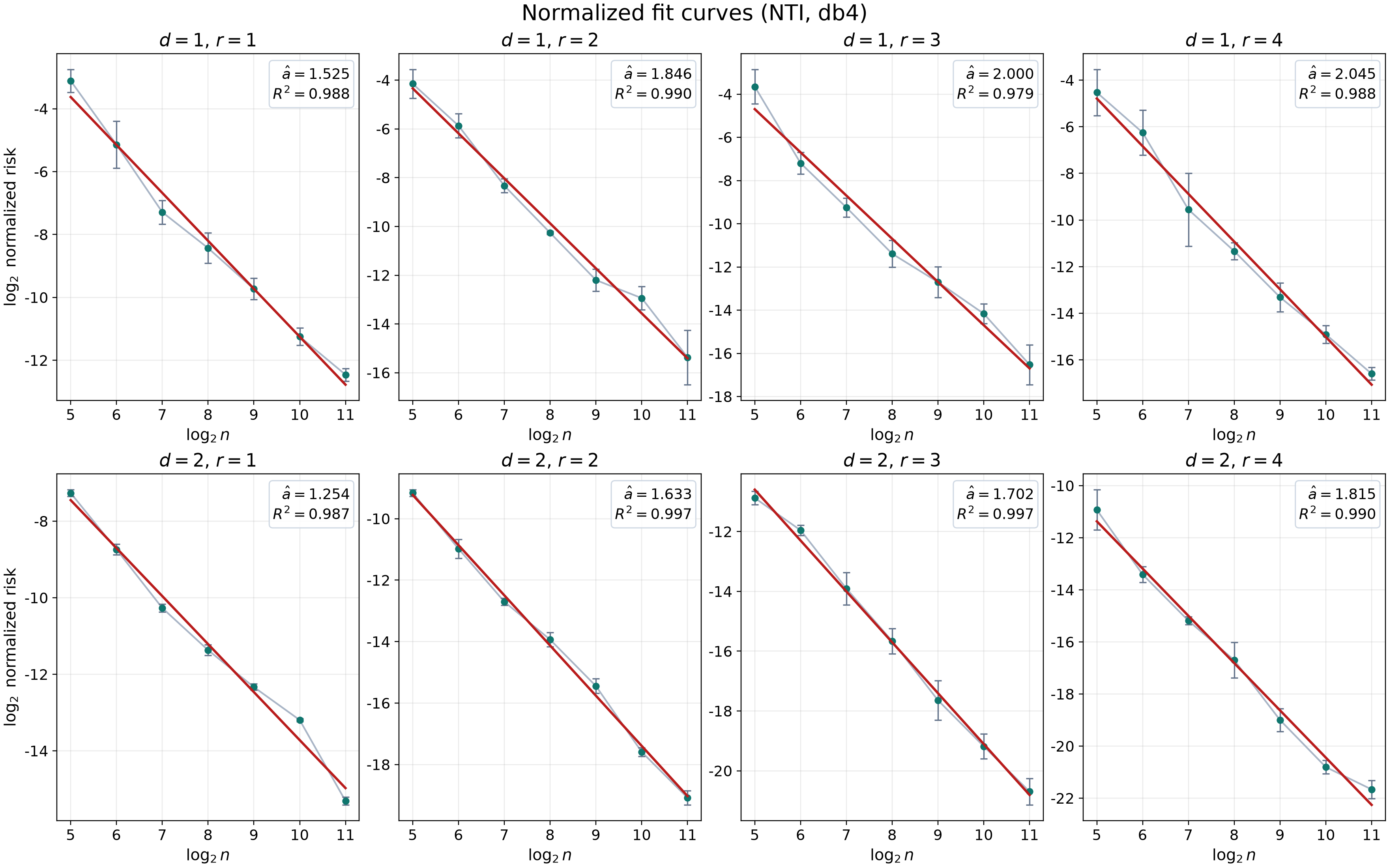}}}
	\par\smallskip
	\subfloat{%
		\includegraphics[width=0.8\textwidth]{\detokenize{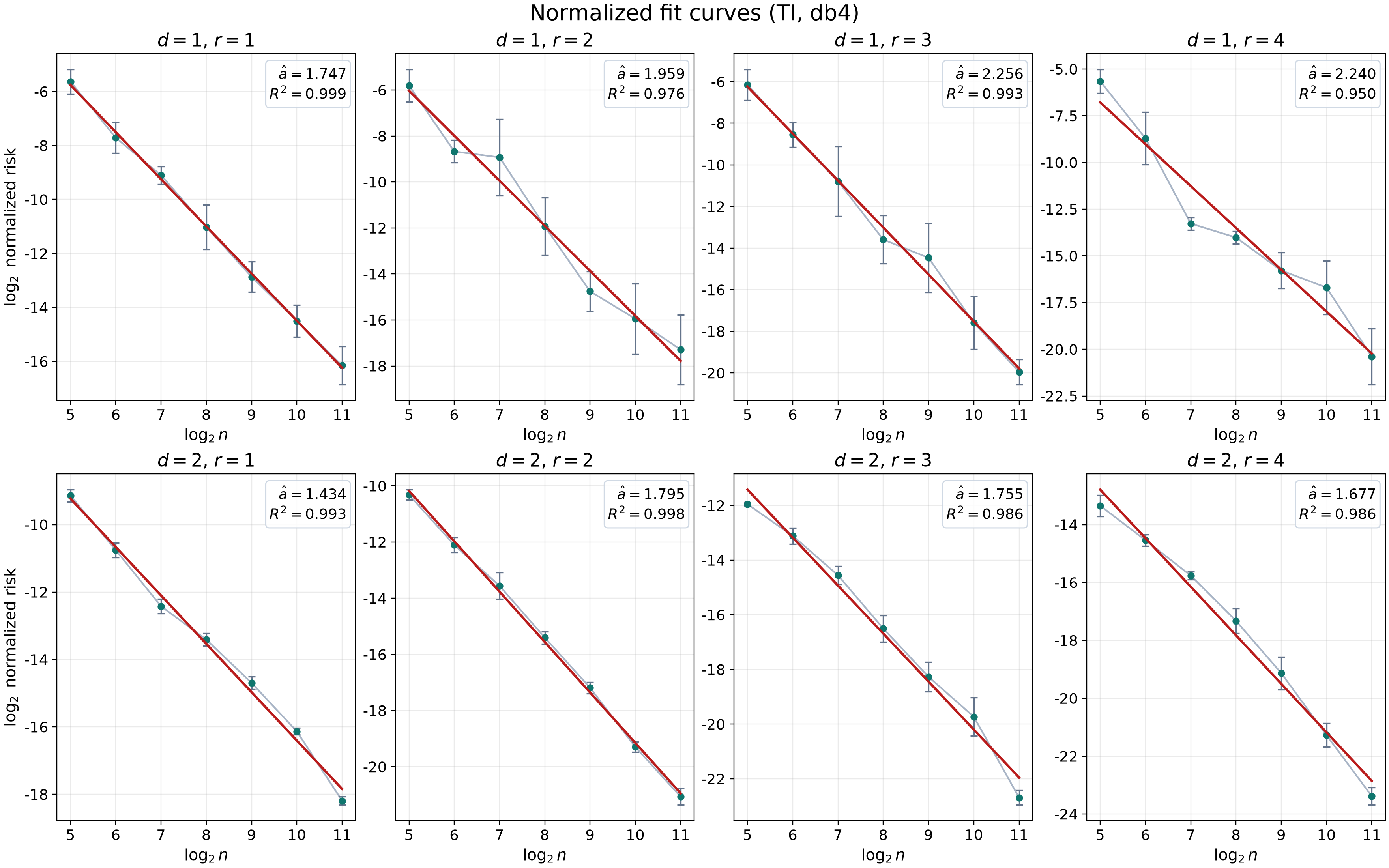}}}
	\caption{Learning curves for $\mathrm{db}4$. Markers and error bars summarize five independent runs. The red lines show the least-squares fits.}
	\label{fig:fit-panels-db4}
\end{figure}

Figure~\ref{fig:fit-panels-db4} shows the learning curves for $\mathrm{db}4$. Each panel plots the normalized mean test risk against the training size on a log-log scale for fixed $(d,r)$. We fit these curves across all $64$ configurations. Their $R^2$ values range from $0.922$ to $0.999$, with a median of $0.985$. The $R^2$ exceeds $0.95$ in $58$ configurations, including all $16$ with $\mathrm{db}4$.

\begin{figure}[h!]
	\centering
	\includegraphics[width=0.8\textwidth]{\detokenize{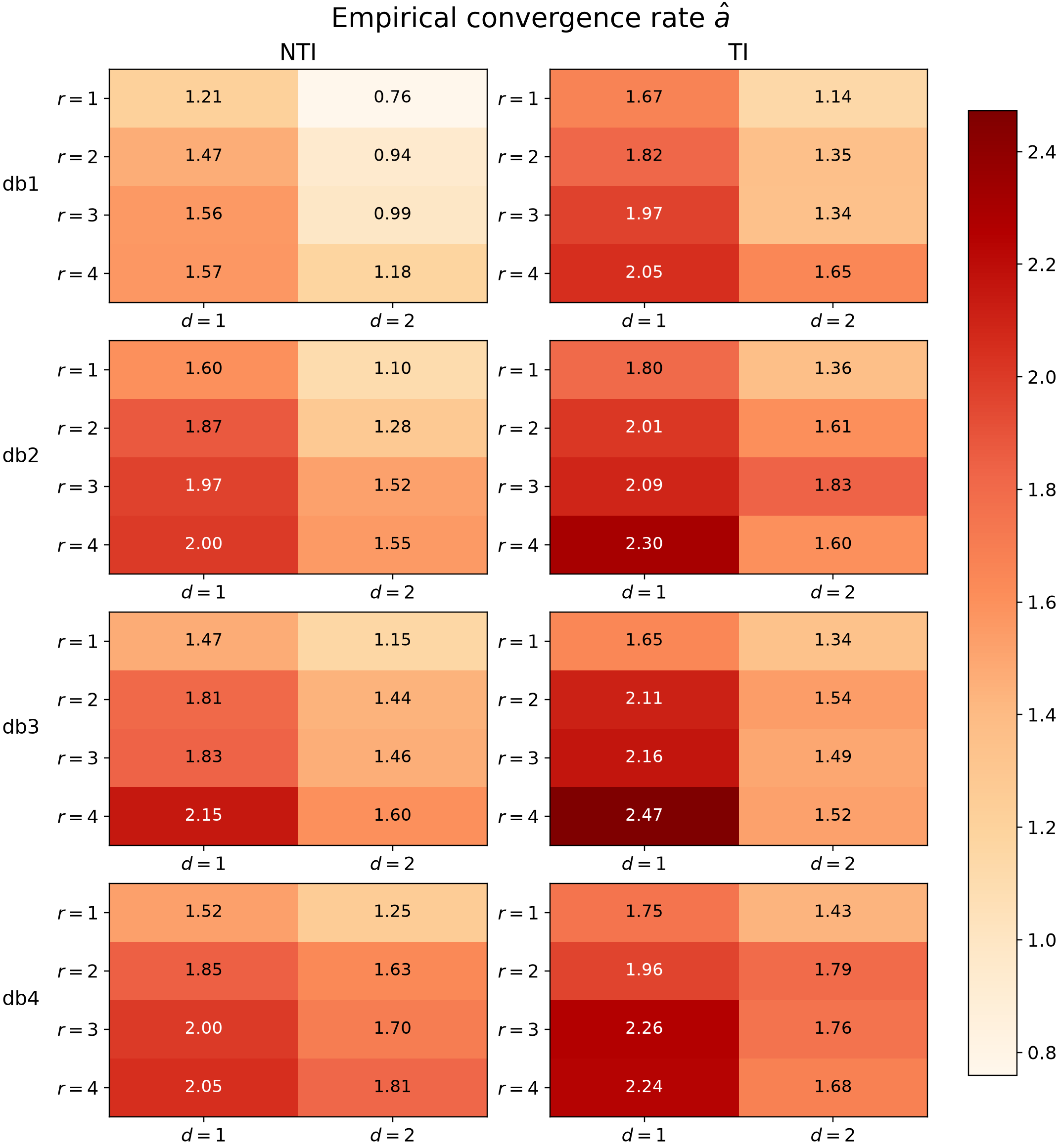}}
	\caption{Empirical convergence-rate heatmaps. Rows correspond to the wavelets $\mathrm{db}1$--$\mathrm{db}4$, the two main columns correspond to the non-translation invariant and translation invariant operators, and each panel compares the fitted rate $\hat a$ across input regularities $r$ and dimensions $d$.}
	\label{fig:heatmap-all-wavelets}
\end{figure}

Figure~\ref{fig:heatmap-all-wavelets} shows the fitted exponents $\hat a$ for all $64$ configurations. For each fixed pair $(d,M)$, the smallest exponent occurs at $r=1$ for both operators. As $r$ increases, $\hat a$ increases strictly in all eight cases for the non-translation invariant operator and in three of the eight cases for the translation invariant operator. For these order-zero operators, the theoretical exponent increases with $r$ up to $r=M$ in the non-translation invariant case and is independent of $r$ in the translation invariant case.

In all $32$ matched comparisons, the fitted exponent is smaller for $d=2$ than for $d=1$. The overall trend also favors higher-order wavelets: for $14$ of the $16$ choices of operator, dimension, and input regularity, the mean exponent for $\mathrm{db}3$ and $\mathrm{db}4$ exceeds that for $\mathrm{db}1$ and $\mathrm{db}2$. We also observe that the translation invariant operator has a larger fitted exponent in $30$ of the $32$ matched comparisons.

\section{Conclusion}\label{section: Conclusion}

We study the data-driven learning of linear integral operators whose non-standard wavelet representations are numerically sparse. This structure aligns with the architecture of BCR-Net. We show that a linear BCR-Net exactly represents the truncated and compressed operator, establish deterministic bounds for the truncation and compression errors, and derive statistical estimates for the ERM estimator. Combining these estimates yields a high-probability polynomial generalization bound that explicitly quantifies the effects of the spatial dimension, input regularity, operator order, wavelet vanishing moments, and translation invariance. For operators of order zero, our experiments examine how the empirical rates vary with dimension, input regularity, the number of vanishing moments, and translation invariance.

The present analysis relies essentially on linearity that makes it possible to represent the compressed operator exactly and to control the statistical complexity through the polynomial dependence of the network output on its parameters. Simply introducing nonlinear activation functions does not, by itself, extend the theory to general nonlinear operators. Broad nonlinear operator classes subject only to finite-order smoothness always exhibit non-algebraic complexity. Any nonlinear extension must therefore identify additional structure that plays the role of wavelet compressibility in the linear setting. One possible direction is to consider nonlinear operators $\mathcal{G}$ whose Fr\'echet derivatives $D\mathcal{G}$ admit uniformly compressible non-standard wavelet representations over the input class. A BCR-Net with nonlinear activation functions could then model input-dependent interactions among sparse multiscale components rather than a single fixed sparse linear transformation. Establishing algebraic rates under such multiscale structural assumptions would clarify whether the present framework can be extended beyond linear cases. Other future directions include boundary-adapted wavelets on nonperiodic domains and learning from noisy output observations.

\bibliographystyle{plain}
\bibliography{references}
\end{document}